\documentclass[preprint,12pt]{elsarticle}

\usepackage[T1]{fontenc}
\usepackage{amsmath,amssymb,mathtools}
\usepackage{amsthm}
\usepackage{enumitem}
\usepackage[colorlinks=true,linkcolor=blue,citecolor=blue,urlcolor=blue]{hyperref}

\journal{Fuzzy Sets and Systems}
\biboptions{sort&compress}

\newtheorem{theorem}{Theorem}[section]
\newtheorem{lemma}[theorem]{Lemma}
\newtheorem{proposition}[theorem]{Proposition}
\newtheorem{corollary}[theorem]{Corollary}
\theoremstyle{definition}
\newtheorem{definition}[theorem]{Definition}
\newtheorem{example}[theorem]{Example}
\newtheorem{problem}[theorem]{Problem}
\theoremstyle{remark}
\newtheorem{remark}[theorem]{Remark}

\newcommand{\Rbar}{\overline{\mathbb{R}}}
\newcommand{\FR}{\mathbb{R}(I)}
\newcommand{\eps}{\varepsilon}
\newcommand{\FTop}{\mathcal{T}}
\newcommand{\ud}[1]{\underline{#1}}
\newcommand{\meet}{\wedge}
\newcommand{\join}{\vee}

\begin{document}

\begin{frontmatter}

\title{Endpoint liftings of t-norms to Hutton's fuzzy unit interval}

\author[cuit]{Zhen-Yu Xiu\corref{cor1}}
\ead{xyz198202@163.com}
\author[qnu]{Fu-Gui Shi}
\ead{fuguishi@bit.edu.cn}
\cortext[cor1]{Corresponding author.}
\address[cuit]{College of Applied Mathematics, Chengdu University of
Information Technology, Chengdu, Sichuan, China}
\address[qnu]{School of Mathematics and Computer Science, Quanzhou
Normal University, Quanzhou 362000, Fujian, China}

\begin{abstract}
Exact endpoint prescriptions for lifting scalar t-norms to Hutton's
fuzzy unit interval are investigated. A weak lifting prescribes the
first endpoint family, whereas a strong lifting prescribes both endpoint
families. It is proved that weak liftability is equivalent to the
preservation of coordinatewise decreasing limits. Endpoint locality
together with invariance of the sharp axis characterizes the unique
strong liftings of continuous t-norms. Within the weakly liftable class,
a lattice residuum exists exactly in the continuous case, and its first
endpoint is given by a cross-grade envelope. The endpoint topology is
induced by a complete, nonseparable supremum metric, under which the
liftings of continuous t-norms are uniformly continuous. By contrast,
for Shi's $D$-induced fuzzifying topology, translation by the lifted
product is continuous exactly when the multiplier is sharp. These
results distinguish exact endpoint realizability from the existence
alone of a pair-induced t-norm.
\end{abstract}


\end{frontmatter}

\section{Introduction}

Triangular norms (t-norms) model conjunction in fuzzy logic and originated
in the theory of probabilistic metric spaces
\cite{SchweizerSklar1983,Hajek1998,Klement2000}. Their extension from the
real unit interval to bounded lattices and fuzzy-valued carriers has been
studied from algebraic, logical, and convolution-based viewpoints
\cite{Saminger2006,MizumotoTanaka1976,WalkerWalker2005,
GeraDombi2008,Deschrijver2004}. This paper considers t-norms on Hutton's
fuzzy unit interval $[0,1](I)\subset\FR$ that agree with a scalar t-norm
on sharp values and act grade by grade on endpoint coordinates.

Hutton's interval and the associated fuzzy real line were developed in
\cite{Hutton1975,Gantner1978,Rodabaugh1982}; see also
\cite{GutierrezKubiak2015}. Each $x\in[0,1](I)$ is determined by a
decreasing endpoint function $\eps(\cdot,x)$ and an increasing endpoint
function $\sigma(\cdot,x)$. The two families are linked by monotonicity,
one-sided continuity, and mutual reconstruction identities. Consequently,
applying a scalar t-norm independently at each grade need not produce the
endpoints of an admissible Hutton element. This is the endpoint
realizability obstruction underlying the present work; it also occurs in
Shi's endpoint formulas for arithmetic and the associated fuzzifying
pseudo-metric \cite{Shi2024,Shi2026}.

An endpoint lifting transfers a scalar t-norm $T$ on $I$ to a Hutton
t-norm while preserving the sharp embedding. A weak lifting prescribes
the first endpoint family, whereas a strong lifting requires the same
$T$ to act on both endpoint families. The distinction concerns the
amount of prescribed endpoint data, not the t-norm axioms. Two questions
are addressed. The forward question asks when the prescribed endpoints
are realizable and define a Hutton t-norm. The converse question asks
which intrinsic conditions on a Hutton t-norm force an exact scalar
endpoint representation.

For $T:I^2\to I$, the established max--min extension
\cite{WalkerWalker2005,GeraDombi2008} is
\[
(f\star_T g)(r)=\sup_{T(u,v)=r}\min\{f(u),g(v)\}.
\]
For continuous $T$, Proposition~\ref{prop:extension} recovers this formula
on the chosen left-continuous representatives. Related tensor-product
descriptions are given in \cite{GutierrezHohleKubiak2017}. More recently,
Wu, Sun and Lai introduced pair-induced operations $T_1\star T_2$ in a
right-continuous step-function model \cite{WuSunLai2026}. Since $T_M$ is
continuous, their result \cite[Theorem~4.2]{WuSunLai2026} shows that
$T\star T_M$ is a t-norm for every scalar t-norm $T$. This existence
result does not decide whether
the exact endpoint identities used here are realizable. On generating
step elements, a continuous endpoint lifting has component pair
$(T,T_M)$ rather than $(T,T)$; the representative-level distinction is
discussed in Remark~\ref{rem:pair-induced-comparison}. Thus neither the
max--min formula nor the existence of the pair-induced t-norm is claimed
as new.

Related work on type-2 and normal convex fuzzy truth values studies
closure, residuation, and extension axioms
\cite{Li2015,Zhang2016,WangHu2015,WangWan2018,WuZhuChen2023,
ZhangHuWu2025}. Those constructions use different carriers or neutral
elements and do not provide the endpoint realizability criterion or the
intrinsic classification sought here. Residuation adds a further
constraint: pointwise scalar residuals need not form an admissible
endpoint family, so a cross-grade envelope is required. Topologically,
the endpoint topology and Shi's $D$-induced fuzzifying topology record
different aspects of convergence and therefore lead to different
continuity problems.

The main contributions are as follows.
\begin{enumerate}[label=\textup{(\roman*)}]
\item Weak endpoint liftability is equivalent to preservation of
coordinatewise decreasing limits. The drastic product shows that this
condition is strictly weaker than continuity. In the converse direction,
endpoint locality and invariance of the sharp axis characterize precisely
the strong endpoint liftings of continuous t-norms
(Theorems~\ref{thm:weakcriterion} and~\ref{thm:classification}).
\item Within the weakly liftable class, a lattice residuum exists exactly
when the scalar t-norm is continuous. Its first endpoint is determined by
an explicit cross-grade envelope rather than an unconstrained pointwise
formula (Theorem~\ref{thm:residuation}).
\item The endpoint topology is induced by a complete, nonseparable
supremum metric, under which the liftings of continuous t-norms are
uniformly continuous. By contrast, a product translation is continuous
for the $D$-induced fuzzifying topology exactly when its multiplier is
sharp (Theorems~\ref{thm:metric-topology}, \ref{thm:unif},
and~\ref{thm:transl}).
\end{enumerate}
The classification is confined to endpoint-local operations, and the
$D$-continuity criterion is specific to the product lifting. Further
algebraic consequences are obtained from the two canonical axes.

Section~\ref{sec:prelim} recalls the endpoint identities used throughout.
Section~\ref{sec:htnorm} develops the lifting constructions and examples.
Section~\ref{sec:topology} studies the two continuity structures.
Classification, residuation, and algebraic consequences are treated in
Sections~\ref{sec:local} and~\ref{sec:axes}. Section~\ref{sec:conclusion}
summarizes the conclusions and records two open problems.

\section{Preliminaries}\label{sec:prelim}

Throughout, $I=[0,1]$, $a'=1-a$ denotes the order-reversing involution of
$I$, and $\Rbar=[-\infty,+\infty]$.
We use $u_n\downarrow u$ (respectively, $u_n\uparrow u$) to mean that
$(u_n)$ is nonincreasing (respectively, nondecreasing) and converges to
$u$. The notation $b\uparrow a$ means that $b$ approaches $a$ from
below.

\begin{definition}[\cite{Klement2000}]
\label{def:tnorm-I}
A mapping $T:I^2\to I$ is called a \emph{t-norm on $I$} if, for all
$r,s,u\in I$,
\begin{enumerate}[label=\textup{(T\arabic*)}]
\item $T(r,s)=T(s,r)$;
\item $T(T(r,s),u)=T(r,T(s,u))$;
\item $s\le u$ implies $T(r,s)\le T(r,u)$;
\item $T(r,1)=r$.
\end{enumerate}
A t-norm on $I$ is called \emph{continuous} if it is continuous as a
mapping from $I^2$ to $I$.
\end{definition}

\begin{definition}[\cite{Hutton1975,Gantner1978,Shi2026}]
\label{def:Hutton-interval}
We identify each equivalence class in the fuzzy real line $\FR$ with its
left-continuous decreasing representative $x:\Rbar\to I$, where
\[
x(-\infty)=\sup_{t\in\mathbb R}x(t)=1,
\qquad
x(+\infty)=\inf_{t\in\mathbb R}x(t)=0.
\]
The sharp value $\ud r$ is represented by $\mathbf1_{(-\infty,r]}$.
Hutton's fuzzy unit interval is
\[
[0,1](I)=\{x\in\FR:x(t)=1\ (t\le0),\ x(t)=0\ (t>1)\}.
\]
For $x,y\in[0,1](I)$, define the pointwise order by
\[
x\preceq y
\quad\Longleftrightarrow\quad
x(t)\le y(t)\qquad\text{for every }t\in\Rbar.
\]
\end{definition}

\begin{remark}\label{rem:obstacle}
As established in \cite{Shi2026}, multiplication is defined for positive
fuzzy numbers, negative fuzzy numbers, and $\ud0$. Every nonzero element
of $[0,1](I)$ is positive in that sense, so multiplication is defined on
the entire Hutton interval.
\end{remark}

\begin{definition}[\cite{Shi2026}]
\label{def:endpoint-coordinates}
For $a\in(0,1]$ and $x\in\FR$, define
\[
\eps(a,x)=\max\{t\in\Rbar:a\le x(t-)\},
\qquad
\sigma(a,x)=\min\{t\in\Rbar:a\le x(t+)'\}.
\]
We call $\eps(\cdot,x)$ and $\sigma(\cdot,x)$ the two
\emph{endpoint-coordinate maps} of $x$. For each grade $a$, the values
$\eps(a,x)$ and $\sigma(a,x)$ are called the \emph{endpoint coordinates}
of $x$ at grade $a$.
\end{definition}

\begin{lemma}[\cite{Shi2026}]
\label{lem:endpoint-identities}
For every $x\in\FR$ and $a\in(0,1]$, the endpoint-coordinate maps satisfy
\begin{align}
\eps(a,x)&=\bigwedge_{b<a}\eps(b,x),
\label{eq:E-left}\\
\sigma(a,x)&=\bigvee_{b<a}\sigma(b,x),
\label{eq:S-left}\\
\sigma(a,x)&=\bigvee_{\gamma>a'}\eps(\gamma,x),
\label{eq:S-from-E}\\
\eps(a,x)&=\bigwedge_{\gamma>a'}\sigma(\gamma,x).
\label{eq:E-from-S}
\end{align}
Moreover, $\eps(\cdot,x)$ is decreasing and $\sigma(\cdot,x)$ is
increasing in $a$. If $x\in[0,1](I)$, then
$0\le \eps(a,x),\sigma(a,x)\le1$. The endpoint coordinates obey the
generalized-inverse relations
\begin{align}
\eps(a,x)\ge r&\iff a\le x(r-),
\label{eq:E-evaluation}\\
\sigma(a,x)\le r&\iff a\le x(r+)'.
\label{eq:S-evaluation}
\end{align}
The chosen representative is recovered by
\begin{equation}
x(r)=\sup\bigl(\{a\in(0,1]:r\le \eps(a,x)\}\cup\{0\}\bigr),
\qquad r\in\mathbb R.
\label{eq:representative-reconstruction}
\end{equation}
In particular, the two endpoint-coordinate maps determine $x$ uniquely.
For $x,y\in[0,1](I)$, the order has the equivalent characterizations
\begin{align*}
x\preceq y
&\quad\Longleftrightarrow\quad
\eps(a,x)\le\eps(a,y)\quad(0<a\le1)\\
&\quad\Longleftrightarrow\quad
\sigma(a,x)\le\sigma(a,y)\quad(0<a\le1).
\end{align*}
\end{lemma}

\begin{proposition}[\cite{Shi2026}]
\label{prop:arithmetic-identities}
For $a\in(0,1]$, the following identities hold whenever the displayed
expressions are defined:
\begin{align}
\eps\bigl(a,y\ominus x\bigr)&=\eps(a,y)-\sigma(a,x),
\label{eq:sub-E}\\
\sigma\bigl(a,y\ominus x\bigr)&=\sigma(a,y)-\eps(a,x),
\label{eq:sub-S}
\end{align}
where $\ominus x=\ud0\ominus x$. Addition is
$x\oplus y=x\ominus(\ominus y)$, with
\begin{align}
\eps\bigl(a,x\oplus y\bigr)&=\eps(a,x)+\eps(a,y),
\label{eq:add-E}\\
\sigma\bigl(a,x\oplus y\bigr)&=\sigma(a,x)+\sigma(a,y).
\label{eq:add-S}
\end{align}
Addition need not preserve $[0,1](I)$. Multiplication is defined for
positive fuzzy numbers and extended by
$x\otimes\ud0=\ud0\otimes x=\ud0$; its endpoints satisfy
\begin{align}
\eps(a,x\otimes y)&=\eps(a,x)\eps(a,y),
\label{eq:product-E}\\
\sigma(a,x\otimes y)&=\sigma(a,x)\sigma(a,y),
\label{eq:product-S}
\end{align}
On $[0,1](I)$, the operation $\otimes$ is commutative and associative
and has neutral element $\ud1$.
\end{proposition}

Following \cite{Shi2026}, define
\[
D(x,y)
=(y\ominus x)\join(x\ominus y)\join\ud0.
\]
This fuzzy-number-valued pseudo-metric induces a fuzzifying topology in
the sense of Ying \cite{Ying1991}. Its restriction to $[0,1](I)$ is
studied in Subsection~\ref{sec:Dtopo}, where it is shown that continuity
need not be preserved by multiplication.

\section{Hutton t-norms and endpoint liftings}\label{sec:htnorm}

\subsection{Basic notions}

Following the standard definition of a t-norm on a bounded poset
\cite{Saminger2006}; see also
\cite[Definition~2.8]{WuSunLai2026}, we use the following specialization
to Hutton's fuzzy unit interval.

\begin{definition}\label{def:Ht-norm}
A mapping
\[
\mathfrak T:[0,1](I)\times[0,1](I)\longrightarrow[0,1](I)
\]
is called a \emph{triangular norm on Hutton's fuzzy unit interval} (a
\emph{Hutton t-norm}) if for all $x,y,z\in[0,1](I)$:
\begin{enumerate}[label=\textup{(HT\arabic*)}]
\item $\mathfrak T(x,y)=\mathfrak T(y,x)$;
\item $\mathfrak T(\mathfrak T(x,y),z)=\mathfrak T(x,\mathfrak T(y,z))$;
\item if $x\preceq y$, then $\mathfrak T(x,z)\preceq\mathfrak T(y,z)$;
\item $\mathfrak T(x,\ud1)=x$.
\end{enumerate}
\end{definition}

\begin{remark}
The ordered set $([0,1](I),\preceq)$ is a bounded lattice with bottom
$\ud0$ and top $\ud1$. Hence every Hutton t-norm is a t-norm on a
bounded lattice in the sense of \cite{Saminger2006}. The present
construction imposes the additional requirement that the operation act
grade by grade on the endpoint coordinates. The general bounded-lattice
theory, including ordinal-sum constructions, does not impose this
requirement and therefore does not yield the realizability criterion,
converse classification, residual envelope, or topological results
proved below.

The bottom element is automatically absorbing. Indeed, monotonicity,
commutativity, and the unit law give
\[
\ud0
\preceq \mathfrak T(x,\ud0)
\preceq \mathfrak T(\ud1,\ud0)
=\mathfrak T(\ud0,\ud1)
=\ud0,
\]
and therefore
\[
\mathfrak T(x,\ud0)=\ud0.
\]
\end{remark}

\begin{definition}\label{def:sharpcompat}
A Hutton t-norm $\mathfrak T$ is said to be \emph{compatible with a
t-norm $T$ on $I$} if
\[
\mathfrak T(\ud r,\ud s)=\ud{T(r,s)},
\qquad r,s\in I.
\]
\end{definition}

A second canonical family complements the sharp elements and enters the
topological and algebraic analysis.

\begin{definition}\label{def:canonical-axes}
The \emph{sharp embedding} is
\[
j:I\longrightarrow[0,1](I),
\qquad j(r)=\ud r.
\]
The \emph{rectangular embedding} is $k:I\to[0,1](I)$, where
\[
k(q)(t)=
\begin{cases}
1,&t\le0,\\
q,&0<t\le1,\\
0,&t>1.
\end{cases}
\]
Its endpoint coordinates are
\[
\eps(a,k(q))=
\begin{cases}
1,&a\le q,\\
0,&a>q,
\end{cases}
\qquad
\sigma(a,k(q))=
\begin{cases}
0,&a\le1-q,\\
1,&a>1-q.
\end{cases}
\]
Both $j$ and $k$ are order embeddings. The parameter of $j(r)$ records
a sharp position, whereas that of $k(q)$ records the height of a
rectangular fuzzy number.
\end{definition}

\begin{definition}\label{def:endpoint-lifting}
Let $T$ be a t-norm on $I$, and let $\mathfrak T$ be a Hutton t-norm
compatible with $T$. We call $\mathfrak T$ a \emph{weak endpoint lifting}
of $T$ if
\begin{equation}
\eps\bigl(a,\mathfrak T(x,y)\bigr)
=T\bigl(\eps(a,x),\eps(a,y)\bigr)
\label{eq:lift-E}
\end{equation}
for all $a\in(0,1]$ and $x,y\in[0,1](I)$. It is called a
\emph{strong endpoint lifting} of $T$ if, in addition,
\begin{equation}
\sigma\bigl(a,\mathfrak T(x,y)\bigr)
=T\bigl(\sigma(a,x),\sigma(a,y)\bigr).
\label{eq:lift-S}
\end{equation}
\end{definition}

A weak lifting therefore prescribes the output through one endpoint
family. A strong lifting must also respect the mutual reconstruction of
both families. The distinction matters because the two endpoint families
cannot be chosen independently.

Every admissible first-endpoint family determines a unique element of
$[0,1](I)$, as recorded next.

\begin{lemma}\label{lem:realize}
Let $E:(0,1]\to I$ be a decreasing function which is left-continuous in the
sense that
\[
E(a)=\bigwedge_{b<a}E(b),
\qquad a\in(0,1].
\]
Then there exists a unique $x\in[0,1](I)$ such that $\eps(\cdot,x)=E$. Its second
endpoint family is the one forced by \eqref{eq:S-from-E}, i.e.
$\sigma(a,x)=\bigvee_{\gamma>a'}E(\gamma)$.
\end{lemma}

\begin{proof}
Uniqueness follows from the reconstruction formula
\eqref{eq:representative-reconstruction}. For existence, put
\[
h(t)=\bigvee\{a\in(0,1]:E(a)\ge t\},
\qquad
x(t)=\bigwedge_{s<t}h(s),
\]
with $\bigvee\emptyset=0$, and set $x(-\infty)=1$ and
$x(+\infty)=0$. Then $x$ is decreasing, equals $1$ on $(-\infty,0]$
and $0$ on $(1,+\infty]$, and is left-continuous because
\[
x(t-)=\bigwedge_{u<t}x(u)
=\bigwedge_{u<t}\bigwedge_{s<u}h(s)
=\bigwedge_{s<t}h(s)=x(t).
\]
Thus $x\in[0,1](I)$. If $t\le E(a)$, then $h(s)\ge a$ for every $s<t$,
so $x(t)\ge a$. Conversely, if $t>E(a)$ and $x(t)\ge a$, choose
$s\in(E(a),t)$. Monotonicity gives
$\{c:E(c)\ge s\}\subset(0,a)$, while $h(s)\ge a$ forces this set to
have supremum $a$. Hence, for every $b<a$, some $c\in(b,a)$ satisfies
$E(c)\ge s$, and therefore
$\bigwedge_{b<a}E(b)\ge s>E(a)$, a contradiction. Consequently
$\{t:a\le x(t)\}=(-\infty,E(a)]$, so $\eps(a,x)=E(a)$. Finally,
\eqref{eq:S-from-E} gives
$\sigma(a,x)=\bigvee_{\gamma>a'}E(\gamma)$.
\end{proof}

\subsection{Product model and continuous endpoint liftings}\label{sec:lifting}

The multiplication of Hutton fuzzy numbers provides the basic product
model.

\begin{theorem}\label{thm:product}
The restriction
\[
\otimes:[0,1](I)\times[0,1](I)\longrightarrow[0,1](I)
\]
of the multiplication of \cite{Shi2026} is a Hutton t-norm, and it is
compatible with the product t-norm $T_P(r,s)=rs$ on $I$.
\end{theorem}

\begin{proof}
By Remark~\ref{rem:obstacle}, multiplication is defined on $[0,1](I)$.
Its endpoints are products in $I$, so closure follows from
Lemma~\ref{lem:realize}. The t-norm axioms follow from scalar
multiplication and endpoint injectivity. On sharp elements,
$\ud r\otimes\ud s=\ud{rs}$.
\end{proof}

The product model motivates the following endpoint construction.
Let $T:I^2\to I$ be a t-norm. For $x,y\in[0,1](I)$ consider the
levelwise expression
\[
F_{x,y}(a)=T(\eps(a,x),\eps(a,y)).
\]
We reconstruct the output from its first endpoint by
\begin{equation}
\bigl(\widehat T(x,y)\bigr)(r)
=\bigvee\left\{a\in(0,1]:T(\eps(a,x),\eps(a,y))\ge r\right\},
\qquad r\in\Rbar,
\label{eq:lift-definition}
\end{equation}
where $\bigvee\emptyset=0$.
Continuity of $T$ ensures that these first endpoints are left-continuous;
topological continuity of the lifted operation is considered in
Section~\ref{sec:topology}.

\begin{lemma}\label{lem:compat}
If $T$ is continuous, then
\begin{align}
T(\eps(a,x),\eps(a,y))
&=\bigwedge_{b<a}T(\eps(b,x),\eps(b,y)),
\label{eq:T-inf}\\
T(\sigma(a,x),\sigma(a,y))
&=\bigvee_{b<a}T(\sigma(b,x),\sigma(b,y)),
\label{eq:T-sup}
\end{align}
and
\[
\bigvee_{\gamma>a'}T(\eps(\gamma,x),\eps(\gamma,y))
=T(\sigma(a,x),\sigma(a,y)).
\]
\end{lemma}

\begin{proof}
As $b\uparrow a$, we have $\eps(b,x)\downarrow \eps(a,x)$ and
$\eps(b,y)\downarrow \eps(a,y)$; continuity and monotonicity of $T$ give
\eqref{eq:T-inf}. For the $\sigma$-endpoints the increasing limit gives
\eqref{eq:T-sup}. The last identity follows from
$\sigma(a,x)=\bigvee_{\gamma>a'}\eps(\gamma,x)$, $\sigma(a,y)=\bigvee_{\gamma>a'}\eps(\gamma,y)$ and the
continuity of $T$.
\end{proof}

The endpoint construction is well defined for every continuous scalar
t-norm.

\begin{theorem}
\label{thm:lifting}
Let $T$ be a continuous t-norm on $I$. Then the operation
\[
\widehat T:[0,1](I)^2\longrightarrow[0,1](I)
\]
defined by \eqref{eq:lift-definition} is well defined and is a strong
endpoint lifting of $T$. In particular, \eqref{eq:lift-E} and
\eqref{eq:lift-S} hold with $\mathfrak T=\widehat T$.
\end{theorem}

\begin{proof}
By \eqref{eq:T-inf}, the function
\[
F(a)=T(\eps(a,x),\eps(a,y))
\]
is decreasing and satisfies $F(a)=\bigwedge_{b<a}F(b)$. Hence
Lemma~\ref{lem:realize} yields a unique element of $[0,1](I)$, denoted
$\widehat T(x,y)$, whose first endpoint family is $F$; this proves
\eqref{eq:lift-E}. By \eqref{eq:E-evaluation}, the left-limit function of
this element is $r\mapsto\bigvee\{a:F(a)\ge r\}$, which is exactly the
right-hand side of \eqref{eq:lift-definition}, so the two definitions
agree. Identity \eqref{eq:lift-S} then follows from \eqref{eq:S-from-E}
and the last identity of Lemma~\ref{lem:compat}:
\[
\sigma\bigl(a,\widehat T(x,y)\bigr)
=\bigvee_{\gamma>a'}F(\gamma)
=\bigvee_{\gamma>a'}T(\eps(\gamma,x),\eps(\gamma,y))
=T(\sigma(a,x),\sigma(a,y)).
\]

Commutativity, associativity, monotonicity and the unit law follow
by applying the corresponding scalar laws to the first endpoints and
using injectivity. Since $\eps(a,\ud r)=r$, sharp-value compatibility
also follows: $\widehat T(\ud r,\ud s)=\ud{T(r,s)}$.
\end{proof}

For continuous t-norms, the endpoint construction recovers the
established max--min representation.

\begin{proposition}
\label{prop:extension}
For a continuous t-norm $T$ on $I$, restrict the left-continuous
representatives $x,y\in[0,1](I)$ to $I$. Then for $r\in I$,
\[
\widehat T(x,y)(r)
=\max_{\substack{u,v\in I\\T(u,v)\ge r}}
\min\{x(u),y(v)\}
=\max_{\substack{u,v\in I\\T(u,v)=r}}\min\{x(u),y(v)\}.
\]
Thus, on the chosen left-continuous representatives, the endpoint
lifting has the usual max--min formula of
\cite{WalkerWalker2005,GeraDombi2008}.
\end{proposition}
\begin{proof}
The restrictions of the decreasing left-continuous representatives are
upper semicontinuous. The constraint set is nonempty and compact,
since $T$ is continuous and $T(1,1)=1$. The displayed maximum is attained.
For $a>0$, its value is at least $a$ if and only if some feasible pair
satisfies $u\le \eps(a,x)$ and $v\le \eps(a,y)$. By monotonicity, this is
equivalent to $T(\eps(a,x),\eps(a,y))\ge r$: the reverse implication uses the
pair $(\eps(a,x),\eps(a,y))$. The same equivalence holds for
$\widehat T(x,y)(r)\ge a$ by endpoint reconstruction. Equality follows
by testing all positive $a$.
For equality with the equality-fiber extension, take any pair with
$T(u,v)\ge r$. The continuous function $t\mapsto T(tu,tv)$ takes values
$0$ and $T(u,v)$ at $0$ and $1$, so some $t\in[0,1]$ gives $T(tu,tv)=r$.
Since $x,y$ are decreasing,
$\min\{x(tu),y(tv)\}\ge\min\{x(u),y(v)\}$.
Hence the equality-fiber maximum is at least the threshold-constraint
maximum. The opposite inequality follows from inclusion of the
constraint sets.
\end{proof}

\begin{remark}\label{rem:pair-induced-comparison}
Under the identification $J(x)(t)=x(t+)$ with the right-continuous model
of \cite{WuSunLai2026}, the step functions satisfy
\[
(T\star T_M)(\langle r,a\rangle,\langle s,b\rangle)
=\langle T(r,s),T_M(a,b)\rangle,
\qquad T_M(a,b)=\min\{a,b\}.
\]
For continuous $T$, this agrees on step elements with the strong lifting;
the components are $(T,T_M)$ rather than $(T,T)$. Since $T_M$ is
continuous, $T\star T_M$ is also a t-norm for arbitrary $T$
\cite[Theorem~4.2]{WuSunLai2026}, although this alone imposes no exact
endpoint identities. Left- and right-continuous representatives differ
at jumps \cite[Remark~3.5(2)]{WuSunLai2026}; accordingly, only the
step-level comparison is used here. The results below rely on the exact
endpoint identities and do not follow from pair-induced existence alone.
\end{remark}

\subsection{Weak and strong endpoint liftings}

For a weak endpoint lifting, the second endpoints are recovered from
\eqref{eq:S-from-E}, but they need not satisfy \eqref{eq:lift-S}. The
drastic product provides a separating example.

\begin{proposition}\label{prop:drastic}
Let $T_{\mathrm{dr}}$ be the drastic product,
\[
T_{\mathrm{dr}}(r,s)=
\begin{cases}
r\meet s,&\max\{r,s\}=1,\\
0,&\text{otherwise}.
\end{cases}
\]
\begin{enumerate}[label=\textup{(\roman*)}]
\item For all $x,y\in[0,1](I)$, the function
$a\mapsto T_{\mathrm{dr}}(\eps(a,x),\eps(a,y))$ is decreasing and left-continuous in the sense
of Lemma~\ref{lem:realize}; hence \eqref{eq:lift-definition} defines a
Hutton t-norm $\widehat T_{\mathrm{dr}}$ compatible with $T_{\mathrm{dr}}$.
\item Formula \eqref{eq:lift-S} fails for $\widehat T_{\mathrm{dr}}$: for the
triangular element $z\in[0,1](I)$ with $\eps(a,z)=1-a$ and $\sigma(a,z)=a$ one has
$\widehat T_{\mathrm{dr}}(z,z)=\ud0$, hence
$\sigma\bigl(1,\widehat T_{\mathrm{dr}}(z,z)\bigr)=0$, whereas
$T_{\mathrm{dr}}(\sigma(1,z),\sigma(1,z))=1$.
\end{enumerate}
\end{proposition}

\begin{proof}
(i) Put $u(a)=\eps(a,x)$, $v(a)=\eps(a,y)$ and
$m(a)=\max\{u(a),v(a)\}$. The function $m$ is decreasing and
left-continuous. Hence $A=\{a:m(a)=1\}$ is empty, all of $(0,1]$,
or $(0,a^*]$. The proposed endpoint equals $\min\{u,v\}$ on $A$ and
zero off $A$, so it is decreasing and left-continuous in every case.
Lemma~\ref{lem:realize} gives closure; the t-norm axioms and sharp-value
compatibility follow on first endpoints as in
Theorem~\ref{thm:lifting}.

(ii) For the triangular element $z$ we have $\eps(a,z)=1-a<1$ for all
$a\in(0,1]$, hence
\[
\eps\bigl(a,\widehat T_{\mathrm{dr}}(z,z)\bigr)
=T_{\mathrm{dr}}(1-a,1-a)=0
\qquad\text{for all }a\in(0,1],
\]
which forces $\widehat T_{\mathrm{dr}}(z,z)=\ud0$ and
$\sigma\bigl(1,\widehat T_{\mathrm{dr}}(z,z)\bigr)=0$.
But $\sigma(1,z)=1$, so
\[
T_{\mathrm{dr}}(\sigma(1,z),\sigma(1,z))
=T_{\mathrm{dr}}(1,1)=1\ne0.
\]
\end{proof}

Weak liftability admits an exact scalar characterization.

\begin{theorem}\label{thm:weakcriterion}
Let $T$ be a t-norm on $I$. The following are equivalent:
\begin{enumerate}[label=\textup{(\roman*)}]
\item For every $x,y\in[0,1](I)$, the function
$a\mapsto T(\eps(a,x),\eps(a,y))$ is the first endpoint of an element of $[0,1](I)$.
\item For all $u_n\downarrow u$ and $v_n\downarrow v$ in $I$,
\[
T(u,v)=\inf_n T(u_n,v_n).
\]
\end{enumerate}
When these conditions hold, the weak endpoint lifting is a Hutton t-norm
compatible with $T$. Thus weak liftability amounts to preservation of
coordinatewise decreasing sequential limits, a condition distinct from
the usual left-continuity in residuation theory.
\end{theorem}
\begin{proof}
Assume (ii). The proposed first endpoint is decreasing. For $a>0$,
choose $b_n\uparrow a$ with $0<b_n<a$. Left-continuity gives
$\eps(b_n,x)\downarrow \eps(a,x)$ and similarly for $y$. Hence (ii) gives
\[
T(\eps(a,x),\eps(a,y))=\inf_n T(\eps(b_n,x),\eps(b_n,y))
=\inf_{0<b<a}T(\eps(b,x),\eps(b,y)).
\]
The realizability lemma therefore defines $\widehat T(x,y)$ uniquely.
We verify the algebraic axioms because no continuity of $T$ is assumed.
For every $a\in(0,1]$, commutativity of $T$ gives
\[
\eps(a,\widehat T(x,y))
=T(\eps(a,x),\eps(a,y))
=\eps(a,\widehat T(y,x)).
\]
Applying the same identity twice and using associativity of $T$ gives
equal first endpoints for
$\widehat T(\widehat T(x,y),z)$ and
$\widehat T(x,\widehat T(y,z))$. If $x\preceq y$, then
$\eps(a,x)\le\eps(a,y)$ by Lemma~\ref{lem:endpoint-identities};
monotonicity of $T$ and the endpoint characterization of $\preceq$
therefore yield
$\widehat T(x,z)\preceq\widehat T(y,z)$. Finally,
\[
\eps(a,\widehat T(x,\ud1))
=T(\eps(a,x),1)=\eps(a,x),
\]
so endpoint injectivity gives $\widehat T(x,\ud1)=x$. The same argument
with sharp inputs gives
$\widehat T(\ud r,\ud s)=\ud{T(r,s)}$. Hence $\widehat T$ is a Hutton
t-norm compatible with $T$.
Conversely, encode arbitrary decreasing sequences $u_n,v_n$ as
left-continuous step endpoints on intervals $(a_{n-1},a_n]$, where
$0=a_0<a_n\uparrow1$, assigning $u,v$ at $1$.
Lemma~\ref{lem:realize} realizes both functions. Under (i), the output
endpoint is left-continuous at $1$, giving (ii).
\end{proof}

The nilpotent minimum separates pair-induced existence from exact
endpoint realizability.

\begin{example}
\label{ex:nilpotent-pair}
Let $T_{\mathrm{nM}}$ be the nilpotent minimum,
\[
T_{\mathrm{nM}}(r,s)=
\begin{cases}
\min\{r,s\},&r+s>1,\\
0,&r+s\le1.
\end{cases}
\]
Because $T_M$ is continuous,
\cite[Theorem~4.2]{WuSunLai2026} implies that
$T_{\mathrm{nM}}\star T_M$ is a t-norm on the right-continuous fuzzy
unit interval. Nevertheless, for $n\ge3$ put
$u_n=v_n=\frac12+\frac1n$. Then $u_n,v_n\downarrow\frac12$, but
\[
T_{\mathrm{nM}}(u_n,v_n)=\frac12+\frac1n\longrightarrow\frac12,
\qquad
T_{\mathrm{nM}}\left(\frac12,\frac12\right)=0.
\]
Thus $T_{\mathrm{nM}}$ fails condition~\textup{(ii)} of
Theorem~\ref{thm:weakcriterion} and admits no weak endpoint lifting.
This example separates the existence of a compatible pair-induced
t-norm from realizability of the exact endpoint prescription.
\end{example}

\begin{remark}\label{rem:weakstrong}
Example~\ref{ex:nilpotent-pair} shows that pair-induced t-norm existence
is weaker than exact endpoint realizability. Proposition~\ref{prop:drastic}
then shows that continuity of $T$ is sufficient but not necessary for
weak liftability, while the strong endpoint identities
\eqref{eq:lift-E}--\eqref{eq:lift-S} require preservation of both
decreasing and increasing endpoint limits. Classical left-continuity
characterizes residuation on $I$
\cite{Klement2000}. In the weakly liftable class it combines with
decreasing-limit preservation to force full continuity.
Theorem~\ref{thm:residuation} gives the resulting exact criterion on
$[0,1](I)$ and its explicit residual formula.
\end{remark}

\subsection{Standard examples and dual operations}\label{sec:examples}

\paragraph{Standard t-norms}
The G\"odel, product, and \L ukasiewicz t-norms have the liftings
\begin{align*}
\widehat T_M(x,y)&=x\meet y,\\
\widehat T_P(x,y)&=x\otimes y,\\
\widehat T_L(x,y)&=((x\oplus y)\ominus\ud1)\join\ud0.
\end{align*}
The first two identities follow from the endpoint formulas. For the
third, \eqref{eq:add-E} and \eqref{eq:sub-E} give
\[
\eps\bigl(a,((x\oplus y)\ominus\ud1)\join\ud0\bigr)
=\max\{0,\eps(a,x)+\eps(a,y)-1\}.
\]

\paragraph{Negation and dual t-conorms.}

Define the natural negation by $N(x)=\ud1\ominus x$. Its endpoints are
\begin{align}
\eps(a,N(x))&=1-\sigma(a,x),
\label{eq:neg-E}\\
\sigma(a,N(x))&=1-\eps(a,x).
\label{eq:neg-S}
\end{align}
Thus $N$ is an order-reversing involution exchanging $\ud0$ and $\ud1$,
and hence a strong negation in the sense of Trillas \cite{Trillas1979}.

For a continuous t-norm $T$, define its dual lifting by
\[
\widehat S_T(x,y)
=N\bigl(\widehat T(N(x),N(y))\bigr).
\]
Using \eqref{eq:neg-E}--\eqref{eq:neg-S},
\[
\eps\bigl(a,\widehat S_T(x,y)\bigr)
=1-T(1-\eps(a,x),1-\eps(a,y)),
\]
so $\widehat S_T$ lifts the dual t-conorm
$S_T(r,s)=1-T(1-r,1-s)$ on $I$. For instance, the dual lifting of
$T_M$ is the join $x\join y$.

\section{Topological properties}\label{sec:topology}

Two topological structures serve different purposes below. The endpoint
topology records simultaneous convergence of all endpoint coordinates.
The $D$-induced fuzzifying topology is generated by fuzzy-number-valued
arithmetic distance and leads to a separate continuity problem.

\subsection{The endpoint topology and its uniform metric}

Equip $I$ with its usual topology. Let $\tau_{\mathrm{ep}}$ be the
coarsest topology on $[0,1](I)$ for which all endpoint maps
\[
x\longmapsto\eps(a,x),
\qquad
x\longmapsto\sigma(a,x),
\qquad 0<a\le1,
\]
are continuous. Equivalently, a subbasis for $\tau_{\mathrm{ep}}$ consists
of the inverse images of open $U\subseteq I$ under these maps. Thus a
net $(x_\lambda)$ converges to $x$ in $\tau_{\mathrm{ep}}$ exactly when
\[
\eps(a,x_\lambda)\longrightarrow\eps(a,x),
\qquad
\sigma(a,x_\lambda)\longrightarrow\sigma(a,x)
\]
for every $a\in(0,1]$.

The definition of the endpoint topology gives joint continuity of every
continuous lifting.

\begin{theorem}\label{thm:epcont}
If $T$ is a continuous t-norm on $I$, then
\[
\widehat T:
([0,1](I),\tau_{\mathrm{ep}})^2
\longrightarrow
([0,1](I),\tau_{\mathrm{ep}})
\]
is jointly continuous.
\end{theorem}

\begin{proof}
The output coordinates are
$\eps\bigl(a,\widehat T(x,y)\bigr)=T(\eps(a,x),\eps(a,y))$ and the corresponding
$\sigma$-formula. They are continuous by continuity of $T$ and the
definition of $\tau_{\mathrm{ep}}$.
\end{proof}

This topology admits a uniform metric representation.
Define
\begin{equation}
d_E(x,y)
=\sup_{a\in(0,1]}
\max\left\{
|\eps(a,x)-\eps(a,y)|,
|\sigma(a,x)-\sigma(a,y)|
\right\}.
\label{eq:endpoint-metric}
\end{equation}
Since the endpoints distinguish the equivalence classes, $d_E$ is a metric
on $[0,1](I)$. Moreover $d_E(\ud r,\ud s)=|r-s|$, so the sharp embedding
is isometric. Related topologies and lattice-valued metrics are studied
in \cite{Zhang2001,HuangShi2008,Shi2020}; no identification with them is
assumed here.

The endpoint metric has an intrinsic one-coordinate formula and strong
global properties.

\begin{theorem}\label{thm:metric-topology}
For $x,y\in[0,1](I)$,
\[
d_E(x,y)=\sup_{0<a\le1}|\eps(a,x)-\eps(a,y)|
=\sup_{0<a\le1}|\sigma(a,x)-\sigma(a,y)|.
\]
The metric $d_E$ induces exactly $\tau_{\mathrm{ep}}$.
Moreover, $([0,1](I),d_E)$ is complete and nonseparable.
\end{theorem}
\begin{proof}
Taking suprema or infima changes two bounded functions by no more than
their uniform distance. The relations \eqref{eq:S-from-E} and
\eqref{eq:E-from-S} therefore prove the two equalities.
Uniform convergence plainly implies convergence of both endpoint
coordinates. We prove the converse topologically at an arbitrary $x$.
Fix $\eta>0$ and choose $\epsilon>0$ such that $2\epsilon<\eta$.
Put $R_x(t)=\sigma(1-t,x)=\sup_{a>t}\eps(a,x)$ for $0\le t<1$.
Choose $N$ with $1/N<\epsilon$ and form a partition of $[0,1]$ from
$\{0,1\}$ and the distinct crossing points
\[
c_k=\sup\bigl(\{a\in(0,1]:\eps(a,x)\ge k/N\}\cup\{0\}\bigr),
\quad k=1,\ldots,N-1.
\]
Write the resulting partition as $0=t_0<t_1<\cdots<t_m=1$.
For consecutive points $s<t$, one has
$R_x(s)-\eps(t,x)\le1/N$: otherwise a grid level $k/N$ between these
values would imply $s<c_k<t$, by the definition of $R_x$ and the
left-continuity of $\eps(\cdot,x)$, contradicting consecutiveness.
Require that $\eps(t_j,y)$ and $R_y(t_{j-1})$ differ from the corresponding
coordinates of $x$ by less than $\epsilon$ at the finitely many partition
points. For $t_{j-1}<a\le t_j$,
\[
\eps(t_j,y)\le \eps(a,y)\le R_y(t_{j-1}),\qquad
\eps(t_j,x)\le \eps(a,x)\le R_x(t_{j-1}).
\]
Hence $|\eps(a,y)-\eps(a,x)|<2\epsilon<\eta$. By the first equality in the
statement, $d_E(x,y)<\eta$. Thus every metric ball contains a
$\tau_{\mathrm{ep}}$ neighborhood, which proves equality of the topologies.

If $(x_n)$ is $d_E$-Cauchy, its first endpoints converge uniformly to a
bounded decreasing function $E$. Uniform limits preserve the identity
$E(a)=\inf_{0<b<a}E(b)$: approximate by one $\eps(\cdot,x_n)$ uniformly and
use that taking an infimum is nonexpansive. Lemma~\ref{lem:realize}
then yields $x\in[0,1](I)$ with first endpoint $E$, and $d_E(x_n,x)\to0$.
Finally the rectangular elements introduced in
Definition~\ref{def:canonical-axes}
satisfy $d_E(k(p),k(q))=1$ whenever $p\ne q$. Their continuum-sized
separated family proves nonseparability.
\end{proof}

Let
\[
\omega_T(\delta)
=\sup\left\{
|T(u,v)-T(u',v')|:
\max(|u-u'|,|v-v'|)\le\delta
\right\}
\]
be the modulus of continuity of $T$; since $T$ is uniformly continuous on
the compact square $I^2$, $\omega_T(\delta)\to0$ as $\delta\to0$.

This modulus gives a uniform estimate for the lifted operation.

\begin{theorem}\label{thm:unif}
For every continuous t-norm $T$,
\[
d_E\bigl(
\widehat T(x_1,y_1),
\widehat T(x_2,y_2)
\bigr)
\le
\omega_T\bigl(
\max\{d_E(x_1,x_2),d_E(y_1,y_2)\}
\bigr).
\]
Hence $\widehat T$ is jointly uniformly continuous with respect to $d_E$.
\end{theorem}

\begin{proof}
Put
\[
\delta=\max\{d_E(x_1,x_2),d_E(y_1,y_2)\}.
\]
For every $a\in(0,1]$, the definition of $\omega_T$ and the endpoint
formulas give
\[
\left|
\eps\bigl(a,\widehat T(x_1,y_1)\bigr)
-\eps\bigl(a,\widehat T(x_2,y_2)\bigr)
\right|
\le \omega_T(\delta).
\]
The same estimate holds for the $\sigma$-coordinates. Taking the
supremum over $a$ and using Theorem~\ref{thm:metric-topology} proves the
asserted inequality.
\end{proof}

For the three standard instances one obtains the sharper estimates
\begin{align*}
d_E(x\meet y,x'\meet y')
&\le
\max\{d_E(x,x'),d_E(y,y')\},\\
d_E(x\otimes y,x'\otimes y')
&\le d_E(x,x')+d_E(y,y'),\\
d_E(\widehat T_L(x,y),\widehat T_L(x',y'))
&\le d_E(x,x')+d_E(y,y').
\end{align*}

\begin{remark}\label{rem:huttontop}
Hutton's original fuzzy topology on $\FR$ is generated by the left and
right evaluation functions, and \eqref{eq:E-evaluation}--%
\eqref{eq:S-evaluation} show that the endpoints are the generalized
inverses of these evaluations. Thus their level cuts describe the basic
endpoint inequalities. We do not identify $\tau_{\mathrm{ep}}$ with that
fuzzy topology: strict inequalities and one-sided limits at jumps require
a separate comparison.
\end{remark}

\subsection{The \texorpdfstring{$D$}{D}-induced fuzzifying
topology}\label{sec:Dtopo}

\subsubsection{The endpoint expression of \texorpdfstring{$D$}{D}}

Restrict the pseudo-metric $D$ of \cite{Shi2026} to $[0,1](I)$ and define, by
the same formula as in \cite{Shi2026},
\[
\FTop_D(A)
=\bigwedge_{x\in A}
\bigvee_{r>0}
\bigwedge_{y\in[0,1](I)\setminus A}D(x,y)(r),
\qquad A\subseteq[0,1](I).
\]
A fuzzifying topology assigns a degree to each ordinary subset. In the
metric construction of \cite{Shi2024,Shi2026},
$\FTop(\emptyset)=\FTop([0,1](I))=1$,
$\FTop(A\cap B)\ge\min\{\FTop(A),\FTop(B)\}$ and
$\FTop(\bigcup_i A_i)\ge\inf_i\FTop(A_i)$.
Recall that a map $f$ between fuzzifying topological
spaces in the sense of Ying \cite{Ying1991} is \emph{continuous} if and
only if
\begin{equation}
\FTop_D\bigl(f^{-1}(A)\bigr)\ge\FTop_D(A)
\qquad\text{for every }A\subseteq[0,1](I).
\label{eq:fuzz-cont}
\end{equation}
Using the subtraction endpoint identities recalled above, set
\[
\Delta_a(x,y)
=\max\left\{
\eps(a,y)-\sigma(a,x),\,
\eps(a,x)-\sigma(a,y),\,
0
\right\}.
\]
Then
\begin{equation}
D(x,y)(r)
=\bigvee\left\{
a\in(0,1]:\Delta_a(x,y)\ge r
\right\}.
\label{eq:D-delta}
\end{equation}
In fact, the first endpoint of
$(y\ominus x)\join(x\ominus y)\join\ud0$ is $\Delta_a(x,y)$:
finite lattice joins take the coordinatewise maximum of first endpoints.
Equation~\eqref{eq:representative-reconstruction} now gives
\eqref{eq:D-delta}. This derivation does not require separate definitions
of the auxiliary quasi-metrics $D_1,D_2$.
Define further
\[
Q_D(x,y)=\bigvee_{r>0}D(x,y)(r).
\]
By \eqref{eq:D-delta},
\begin{equation}
Q_D(x,y)
=\bigvee\left\{
a\in(0,1]:\Delta_a(x,y)>0
\right\}.
\label{eq:QD}
\end{equation}
The negative continuity arguments below follow directly from
\eqref{eq:fuzz-cont}; no transfer of a pairwise continuity criterion
from the ambient fuzzy real line to its subinterval is required.

Equation~\eqref{eq:D-delta} yields the discontinuity criterion needed for
Theorem~\ref{thm:transl}.

\begin{lemma}\label{lem:widthtopology}
Let $v\in[0,1](I)$ and $0<a<1/2$ satisfy $\eps(a,v)>\sigma(a,v)$. Then
\[
\FTop_D([0,1](I)\setminus\{v\})\ge a.
\]
Consequently, if $f(x)\ne f(y)$ and
$Q_D(x,y)<a$ while $\eps(a,f(y))>\sigma(a,f(y))$, then $f$ is not continuous.
\end{lemma}
\begin{proof}
For every $w\in[0,1](I)$ one has $\eps(a,w)\ge \sigma(a,w)$ when $a<1/2$.
Writing $g=\eps(a,v)-\sigma(a,v)>0$, the two numbers
$\eps(a,v)-\sigma(a,w)$ and $\eps(a,w)-\sigma(a,v)$ have sum at least $g$.
Thus $\Delta_a(w,v)\ge g/2$ for every $w$. Choosing any $0<r<g/2$
gives $D(w,v)(r)\ge a$, uniformly in $w$. The definition of
$\FTop_D$ proves the first assertion. For the second put
$A=[0,1](I)\setminus\{f(y)\}$. Then $x\in f^{-1}(A)$ and
$y\notin f^{-1}(A)$, so
\[
\FTop_D(f^{-1}(A))\le\sup_{r>0}D(x,y)(r)
=Q_D(x,y)<a\le\FTop_D(A).
\]
This contradicts \eqref{eq:fuzz-cont}.
\end{proof}

\subsubsection{Characterization of the continuous translations}

Sharp elements are characterized by coincidence of the endpoint
coordinates below the middle grade.

\begin{lemma}\label{lem:sharp-gap}
An element $z\in[0,1](I)$ is sharp if and only if
\[
\eps(a,z)=\sigma(a,z)\qquad(0<a<\tfrac12).
\]
Consequently, if $z$ is not sharp, then there exists
$a_0\in(0,\tfrac12)$ such that $\eps(a_0,z)>\sigma(a_0,z)$.
\end{lemma}

\begin{proof}
The assertion is immediate for a sharp element. Conversely, suppose that
$\eps(a,z)=\sigma(a,z)$ for every $a<1/2$. Since $a<1-a$ and $\eps(\cdot,z)$ is decreasing,
\eqref{eq:S-from-E} gives $\eps(a,z)\ge \sigma(a,z)$, so equality is the only
possible non-strict case. Fix $0<u<v<1$ and choose
$a\in(0,1/2)$ with $a\le u$ and $v\le1-a$. Then
\[
\eps(a,z)=\sigma(a,z)=\bigvee_{\gamma>1-a}\eps(\gamma,z)
\le \eps(v,z)\le \eps(u,z)\le \eps(a,z).
\]
Thus $\eps(u,z)=\eps(v,z)$. Hence $\eps(\cdot,z)$ is constant on $(0,1)$, and
left-continuity at $1$ makes it constant on $(0,1]$. The endpoint
realizability lemma then identifies $z$ with the corresponding sharp
element.
\end{proof}

The sharpness criterion gives a complete characterization of continuous
product translations.

\begin{theorem}\label{thm:transl}
For the multiplication $\otimes$ of \cite{Shi2026}, the translation
\[
L_z(x)=x\otimes z
\]
by a fixed element is continuous with respect to the fuzzifying topology
$\FTop_D$ if and only if $z$ is a sharp element.
\end{theorem}

\begin{proof}
\emph{Sufficiency.} Let $z=\ud c$ be sharp. If $c=0$, then $L_z$ is the
constant map with value $\ud0$, and $L_z^{-1}(A)$ is either $\emptyset$
or $[0,1](I)$; since $\FTop_D(\emptyset)=\FTop_D([0,1](I))=1$, condition
\eqref{eq:fuzz-cont} holds trivially. Assume now $c>0$. Since
$\eps(a,x\otimes\ud c)=c\eps(a,x)$ and $\sigma(a,x\otimes\ud c)=c\sigma(a,x)$, we
have
\[
\Delta_a(x\otimes\ud c,y\otimes\ud c)=c\,\Delta_a(x,y),
\]
and consequently, by \eqref{eq:D-delta},
\begin{equation}
D(x\otimes\ud c,\,y\otimes\ud c)(r)=D(x,y)(r/c),
\qquad r>0.
\label{eq:D-scaling}
\end{equation}
Fix $A\subseteq[0,1](I)$ and put $L=L_{\ud c}$. Scaling of endpoints
makes $L$ injective. If $L^{-1}(A)=\emptyset$, then
$\FTop_D(L^{-1}(A))=1$, so \eqref{eq:fuzz-cont} holds. Otherwise, for
$x\in L^{-1}(A)$ and $u=L(x)$,
\begin{align*}
\sup_{r>0}\inf_{y\notin L^{-1}(A)}D(x,y)(r)
&=\sup_{s>0}\inf_{v\in L([0,1](I))\setminus A}D(u,v)(s)\\
&\ge\sup_{s>0}\inf_{v\notin A}D(u,v)(s).
\end{align*}
The equality uses \eqref{eq:D-scaling} and $s=rc$. Taking the infimum
over $u\in A\cap L([0,1](I))\subseteq A$ yields
$\FTop_D(L^{-1}(A))\ge\FTop_D(A)$, proving continuity.

\emph{Necessity.} Suppose that $z$ is not sharp. By
Lemma~\ref{lem:sharp-gap}, there exists $a_0<\frac12$ such that
\[
\eps(a_0,z)>\sigma(a_0,z).
\]
Take $0<q<a_0$ and
$0<c<d<p\le1$, and consider the step functions
\[
\eps(a,x)=
\begin{cases}
p,&a\le q,\\
c,&a>q,
\end{cases}
\qquad
\eps(a,y)=
\begin{cases}
d,&a\le q,\\
c,&a>q.
\end{cases}
\]
Both are decreasing and left-continuous in the sense of
Lemma~\ref{lem:realize}, hence they are the first endpoint families of
actual elements $x,y\in[0,1](I)$; the second families are determined by
\eqref{eq:S-from-E}, and since $q<\frac12$, one computes
$\sigma(a,x)=\sigma(a,y)=c$ for $a\le1-q$, while $\sigma(a,x)=p$ and $\sigma(a,y)=d$ for
$a>1-q$. It follows that
\[
\Delta_a(x,y)>0
\iff
a\le q,
\qquad\text{so}\qquad
Q_D(x,y)=q.
\]
At $a_0$, however, the $\varepsilon$- and $\sigma$-endpoints of both $x$
and $y$ equal $c$ (note that $a_0<\frac12<1-q$), hence
\[
\Delta_{a_0}(x\otimes z,y\otimes z)
=c\bigl(\eps(a_0,z)-\sigma(a_0,z)\bigr)>0,
\]
while $x\otimes z\ne y\otimes z$, since for $a\le q$,
$\eps(a,x\otimes z)=p\eps(a,z)\ne d\eps(a,z)=\eps(a,y\otimes z)$ (here
$\eps(a,z)\ge \eps(a_0,z)>0$). Therefore
\[
Q_D(x\otimes z,y\otimes z)
\ge a_0>q=Q_D(x,y),
\]
Furthermore, $v=y\otimes z$ satisfies
\[
\eps(a_0,v)-\sigma(a_0,v)=c(\eps(a_0,z)-\sigma(a_0,z))>0.
\]
Lemma~\ref{lem:widthtopology} therefore applies directly, since
$Q_D(x,y)=q<a_0$ and $L_z(x)\ne L_z(y)$. Explicitly, with
$A=[0,1](I)\setminus\{v\}$,
\[
\FTop_D(L_z^{-1}(A))\le q<a_0\le\FTop_D(A).
\]
Thus $L_z$ is not continuous.
\end{proof}

The obstruction is the positive endpoint width of a non-sharp output:
Lemma~\ref{lem:widthtopology} supplies a uniform lower bound on the
openness degree of its complement. This reflects the nonzero
self-distance of $D$ at non-sharp elements \cite{Shi2026}, whereas sharp
translations satisfy the scaling law \eqref{eq:D-scaling}.

\section{Classification, order, and residuation}\label{sec:local}

This section classifies endpoint-local Hutton t-norms and studies the
order embedding and residuation of the lifted operations.

\subsection{Endpoint-local classification and order embedding}

\begin{definition}\label{def:local}
A Hutton t-norm $\mathfrak T$ is called \emph{endpoint-local} if there
exist families of binary functions $F_a,G_a:I^2\to I$ such that
\begin{align*}
\eps(a,\mathfrak T(x,y))
&=F_a(\eps(a,x),\eps(a,y)),\\
\sigma(a,\mathfrak T(x,y))
&=G_a(\sigma(a,x),\sigma(a,y)).
\end{align*}
These identities are required for every $a\in(0,1]$ and
$x,y\in[0,1](I)$. No scalar t-norm is assumed in this definition.
\end{definition}

Endpoint locality is a same-grade dependence condition: the output at
grade $a$ may use the two input endpoints at that grade, but no endpoint
information from other grades. Neither $F_a=G_a$, grade independence,
nor the t-norm axioms for these functions are assumed; the classification
derives these properties and continuity of the induced scalar t-norm.

\begin{proposition}\label{prop:unique}
If $\mathfrak T$ is endpoint-local and preserves the sharp elements
in the sense that
\[
\mathfrak T(\ud r,\ud s)=\ud{T(r,s)}
\]
for some t-norm $T$ on $I$, then
\[
F_a(r,s)=G_a(r,s)=T(r,s)
\]
for all $a\in(0,1]$ and $r,s\in I$. Consequently, $\mathfrak T$
satisfies both endpoint
identities \eqref{eq:lift-E} and \eqref{eq:lift-S} with the same scalar
operation $T$.
\end{proposition}

\begin{proof}
Evaluate the two locality identities at $\ud r,\ud s$, whose endpoints
both equal $r,s$. This gives $F_a(r,s)=G_a(r,s)=T(r,s)$.
\end{proof}

Endpoint locality and the sharp axis determine the operation completely.

\begin{theorem}\label{thm:classification}
Let $\mathfrak T$ be an endpoint-local Hutton t-norm which preserves the
sharp axis, in the sense that $\mathfrak T(\ud r,\ud s)$ is sharp for every
$r,s\in I$. Then there is a unique continuous t-norm $T$ on $I$ such that
\[
\mathfrak T=\widehat T.
\]
Conversely, the strong endpoint lifting of every continuous t-norm on
$I$ is an endpoint-local Hutton t-norm preserving the sharp axis.
Consequently, $T\mapsto\widehat T$ is a bijection between the continuous
t-norms on $I$ and the endpoint-local Hutton t-norms that preserve the
sharp axis.
\end{theorem}

\begin{proof}
Since the sharp axis is invariant, define $T:I^2\to I$ by
\[
\mathfrak T(\ud r,\ud s)=\ud{T(r,s)}.
\]
The Hutton t-norm axioms restricted to the order-isomorphic copy
$j(I)=\{\ud r:r\in I\}$ show that $T$ is a t-norm on $I$. By
Proposition~\ref{prop:unique}, the local functions in
Definition~\ref{def:local} satisfy $F_a=G_a=T$ for every $a$, and hence
$\mathfrak T$ satisfies the two endpoint identities with $T$. It remains
to prove that $T$ is continuous.

Choose numbers $0=a_0<a_1<a_2<\cdots<1$ with $a_n\uparrow1$. Let
$u_n\downarrow u$ and $v_n\downarrow v$. Define decreasing functions on
$(0,1]$ by
\[
E(a)=u_n,\quad H(a)=v_n
\quad\text{if }a\in(a_{n-1},a_n],
\qquad E(1)=u,\quad H(1)=v.
\]
Both functions are left-continuous, including at $1$. By
Lemma~\ref{lem:realize}, there exist $x,y\in[0,1](I)$ with $\eps(\cdot,x)=E$ and $\eps(\cdot,y)=H$.
The left-continuity of the output endpoint at $1$ gives
\begin{equation}
T(u,v)
=\eps(1,\mathfrak T(x,y))
=\bigwedge_{b<1}\eps(b,\mathfrak T(x,y))
=\inf_n T(u_n,v_n).
\label{eq:T-from-above}
\end{equation}

Now let $u_n\uparrow u$ and $v_n\uparrow v$. Apply the preceding step
construction to the decreasing sequences $1-u_n\downarrow1-u$ and
$1-v_n\downarrow1-v$, obtaining $p,q\in[0,1](I)$. Set $x=N(p)$ and $y=N(q)$.
By \eqref{eq:neg-S}, the corresponding step values satisfy
$\sigma(a_n,x)=u_n$, $\sigma(a_n,y)=v_n$, $\sigma(1,x)=u$ and $\sigma(1,y)=v$. The
left-continuity of the output $\sigma$-endpoint therefore yields
\begin{equation}
T(u,v)
=\sigma(1,\mathfrak T(x,y))
=\bigvee_{b<1}\sigma(b,\mathfrak T(x,y))
=\sup_n T(u_n,v_n).
\label{eq:T-from-below}
\end{equation}
Thus $T$ preserves coordinatewise monotone limits from above and below.
For an arbitrary sequence $(r_n,s_n)\to(r,s)$, define the coordinatewise
tail bounds
\[
\ell_n=\left(\inf_{k\ge n}r_k,\inf_{k\ge n}s_k\right),
\qquad
h_n=\left(\sup_{k\ge n}r_k,\sup_{k\ge n}s_k\right).
\]
Then $\ell_n\uparrow(r,s)$, $h_n\downarrow(r,s)$, and
$\ell_n\le(r_k,s_k)\le h_n$ coordinatewise whenever $k\ge n$.
Monotonicity of $T$, together with \eqref{eq:T-from-above} and
\eqref{eq:T-from-below}, therefore gives
$T(r_n,s_n)\to T(r,s)$ by squeezing. Hence $T$ is continuous.

Theorem~\ref{thm:lifting} now provides the strong endpoint lifting
$\widehat T$.
The endpoint identities and endpoint injectivity give
$\mathfrak T=\widehat T$. The converse is again
Theorem~\ref{thm:lifting}, while uniqueness follows by evaluation on the
sharp axis.
\end{proof}

\begin{remark}
Endpoint locality is not automatic. Every strong endpoint lifting is
endpoint-local, with $F_a=G_a=T$. By contrast, the weak lifting of the
drastic product in Proposition~\ref{prop:drastic} preserves the sharp
axis but fails the second endpoint identity. If it were endpoint-local,
Proposition~\ref{prop:unique} would force that identity, a contradiction.
Thus the hypothesis separates genuinely same-grade two-endpoint
operations from weak liftings whose second endpoint is recovered through
cross-grade constraints.
\end{remark}

The classification also preserves order. For continuous t-norms
$T_1,T_2$,
\[
T_1\le T_2
\quad\Longleftrightarrow\quad
\widehat T_1(x,y)\preceq\widehat T_2(x,y)
\quad(x,y\in[0,1](I)).
\]
The forward implication follows from the endpoint formulas, and the
reverse implication by evaluation on sharp elements. Thus
$T\mapsto\widehat T$ is an order embedding.

Every t-norm satisfies $T\le T_M$, so every lifting of a continuous t-norm
satisfies
\[
\widehat T(x,y)\preceq x\meet y.
\]
There is no universal lower bound given by the fixed \L ukasiewicz
lifting. Indeed, the order automorphism $\phi(t)=t^2$ transports $T_L$ to
\[
T_\phi(r,s)=\phi^{-1}(T_L(\phi(r),\phi(s)))
=\sqrt{\max\{0,r^2+s^2-1\}},
\]
which is a continuous t-norm, but
\[
T_\phi(4/5,4/5)=\sqrt7/5<3/5=T_L(4/5,4/5).
\]
The same failure occurs on the sharp axis; ordinal-sum classification
up to isomorphism does not imply a pointwise lower bound by $T_L$.

\begin{remark}\label{rem:ordinals}
By the ordinal sum theorem, every continuous t-norm on $I$ decomposes
into product-type and \L ukasiewicz-type summands separated by minima
\cite{Klement2000}. Since the endpoint lifting acts levelwise, at each
level $a$ the position of $(\eps(a,x),\eps(a,y))$ inside the ordinal sum
structure determines which local operation the output uses. The endpoint
curves of a single Hutton fuzzy number may cross several summands, so one
single output may exhibit different local behaviours at different levels.
\end{remark}

\subsection{Arbitrary joins and residuation}\label{sec:residuation}
The decreasing-limit criterion for weak liftability has a complementary
order-theoretic interpretation. General pair-induced operations preserve
finite joins in each argument \cite[Lemma~3.8]{WuSunLai2026}. Here the
issue is preservation of arbitrary joins in the endpoint-lifting
subfamily; this stronger property will be equivalent to continuity and
to the existence of a lattice residuum. The required lattice operations
have a first-endpoint description in which arbitrary joins must be
regularized.

\begin{lemma}
\label{lem:endpointjoins}
The Hutton interval is a complete lattice. For every nonempty family
$(x_i)_{i\in J}$,
\[
\eps\left(a,\bigwedge_i x_i\right)=\inf_i \eps(a,x_i),\qquad
\eps\left(a,\bigvee_i x_i\right)=\inf_{0<b<a}\sup_i \eps(b,x_i).
\]
The empty meet and join are $\ud1$ and $\ud0$, respectively.
\end{lemma}
\begin{proof}
The infimum of decreasing left-continuous endpoint functions remains
left-continuous, since the two infima commute. For the join, put
$H(b)=\sup_i \eps(b,x_i)$ and $F(a)=\inf_{0<b<a}H(b)$.
The function $F$ is decreasing, takes values in $I$, and satisfies
$\inf_{0<c<a}F(c)=F(a)$ by density of the grade interval.
Moreover $F(a)\ge \eps(a,x_i)$ for every $i$. If a left-continuous
endpoint function $G$ dominates every $\eps(\cdot,x_i)$, then
$G(a)=\inf_{b<a}G(b)\ge F(a)$. The realizability lemma therefore
identifies $F$ as the least upper bound. The constants give the bounds.
\end{proof}

Recall the standard order-theoretic notion of residuation
\cite{Galatos2007}. A binary operation $\Rightarrow_T$ on $[0,1](I)$
is called a \emph{lattice residuum} of $\widehat T$ if
\[
\widehat T(x,y)\preceq z
\quad\Longleftrightarrow\quad
y\preceq x\Rightarrow_T z
\]
for all $x,y,z\in[0,1](I)$. Whenever it exists, the residuum is unique.
Since $[0,1](I)$ is a complete lattice by Lemma~\ref{lem:endpointjoins},
it is necessarily given by
\[
x\Rightarrow_T z
=\bigvee\{y\in[0,1](I):\widehat T(x,y)\preceq z\}.
\]

The complete-lattice adjunction criterion yields the exact condition for
residuation.

\begin{theorem}\label{thm:residuation}
Suppose $T$ admits a weak endpoint lifting. The following are equivalent:
\begin{enumerate}[label=\textup{(\roman*)}]
\item $T$ is continuous;
\item every translation $y\mapsto\widehat T(x,y)$ preserves arbitrary
joins in the Hutton lattice;
\item $\widehat T$ admits the lattice residuum $\Rightarrow_T$.
\end{enumerate}
For continuous $T$, let
$u\to_T v=\max\{w:T(u,w)\le v\}$ denote the scalar residuum of $T$ on
$I$ \cite{Klement2000}. The lifted residuum is given by
\begin{equation}
\eps\bigl(a,x\Rightarrow_T z\bigr)
=\inf_{0<b<a}\bigl(\eps(b,x)\to_T \eps(b,z)\bigr).
\label{eq:liftedresiduum}
\end{equation}
In particular, the Hutton interval equipped with a strong endpoint
lifting is a complete commutative integral residuated lattice.
\end{theorem}
\begin{proof}
Assume (i). For fixed $x,z$, put
$R(b)=\eps(b,x)\to_T \eps(b,z)$ and $F(a)=\inf_{0<b<a}R(b)$.
Whether or not $R$ is decreasing, $F$ is decreasing and left-continuous:
$\inf_{0<c<a}\inf_{0<b<c}R(b)=\inf_{0<b<a}R(b)$.
Thus $F$ is realizable. For $b<a$,
$T(\eps(b,x),F(a))\le \eps(b,z)$.
Letting $b\uparrow a$, continuity of $T$ and left-continuity of both
endpoints give $T(\eps(a,x),F(a))\le \eps(a,z)$.
Conversely, if $\widehat T(x,y)\preceq z$, then for $b<a$,
$\eps(a,y)\le \eps(b,y)\le R(b)$, and hence $\eps(a,y)\le F(a)$.
These two implications establish (iii) and formula
\eqref{eq:liftedresiduum}.

The equivalence (ii)$\Leftrightarrow$(iii) is the complete-lattice
adjunction criterion: a map has a right adjoint exactly when it preserves
arbitrary joins. Explicitly, a join-preserving translation has right
adjoint $z\mapsto\bigvee\{y:\widehat T(x,y)\preceq z\}$;
conversely, testing the adjunction against an arbitrary upper bound
shows that a left adjoint preserves joins.

Finally assume (ii). For $s_n\uparrow s$, the join of the sharp elements
$\ud{s_n}$ is $\ud s$ by Lemma~\ref{lem:endpointjoins}.
Applying (ii) to translation by $\ud r$ gives
$T(r,s)=\sup_n T(r,s_n)$.
Commutativity gives the same property in the first coordinate, and
applying the two one-coordinate identities successively shows
$T(r,s)=\sup_n T(r_n,s_n)$ for $r_n\uparrow r$, $s_n\uparrow s$.
Theorem~\ref{thm:weakcriterion} already supplies decreasing-limit
preservation. Squeezing arbitrary convergent sequences between
coordinatewise monotone bounds proves continuity of $T$.
\end{proof}

\begin{remark}
Residuation for the Hutton order differs from the max--min extension of
an implication on $I$ \cite{GeraDombi2008,WangWan2018}. Formula
\eqref{eq:liftedresiduum} follows from adjunction and endpoint constraints;
for earlier residual formulas, see \cite{Li2015,Zhang2016}.
\end{remark}

Formula~\eqref{eq:liftedresiduum} simplifies considerably on the
rectangular axis.

\begin{corollary}
For every continuous $T$ and $p,q\in I$,
\[
k(p)\Rightarrow_T k(q)=
\begin{cases}\ud1,&p\le q,\\k(q),&p>q.\end{cases}
\]
Thus the rectangular axis carries the G\"odel residual as well as the
minimum multiplication, independently of the chosen t-norm $T$ on $I$.
\end{corollary}
\begin{proof}
On Boolean endpoint values the residuum on $I$ satisfies
$0\to_T0=0\to_T1=1\to_T1=1$ and $1\to_T0=0$.
The pointwise residual is identically $1$ when $p\le q$; when $p>q$,
the envelope in \eqref{eq:liftedresiduum} is $1$ for $a\le q$ and $0$
for $a>q$. These are the endpoints of $\ud1$ and $k(q)$, respectively.
\end{proof}

The envelope in \eqref{eq:liftedresiduum} is already necessary for the
product t-norm, because pointwise scalar residuals need not form an
admissible endpoint family.

\begin{example}\label{ex:constraint}
For the product t-norm, consider the greatest $y$ satisfying
$x\otimes y\preceq z$, where
\[
\eps(a,x)=\begin{cases}4/5,&a\le1/2,\\1/5,&a>1/2,\end{cases}
\qquad
\eps(a,z)=\begin{cases}2/5,&a\le1/2,\\3/10,&a>1/2.\end{cases}
\]
The pointwise residuum on $I$ equals $1/2$ on $(0,1/2]$ and $1$
on $(1/2,1]$. It is increasing at the break and cannot be a first
endpoint. Formula~\eqref{eq:liftedresiduum} instead gives the constant
endpoint $1/2$, so $x\Rightarrow_{T_P}z=\ud{1/2}$.
Indeed, feasibility gives $\eps(a,y)\le1/2$ for $a\le1/2$; monotonicity
extends this bound to all grades. The bound is attained because
$x\otimes\ud{1/2}$ has first endpoints $2/5$ and $1/10$ on the two intervals.
Thus the envelope returns the greatest feasible Hutton element, whereas
the pointwise residuals are not admissible.

On sharp inputs no correction is needed:
$\ud r\Rightarrow_T\ud s=\ud{r\to_T s}$.
The weak drastic lifting has no lattice residuum, since the drastic
t-norm on $I$ is not continuous.
\end{example}

\section{Canonical axes and algebraic consequences}\label{sec:axes}

The two embeddings in Definition~\ref{def:canonical-axes} isolate
algebraic features that are not visible on the scalar unit interval.

\subsection{Canonical axes and mixed values}
The sharp embedding preserves the original operation:
$\widehat T(j(r),j(s))=j(T(r,s))$.

The rectangular embedding $k$ is another order-isomorphic copy of the
unit interval. While $j(r)$ encodes a sharp position, $k(q)$ encodes the
height of a rectangular fuzzy number.

Every continuous lifting restricts to the minimum operation on the
rectangular axis.

\begin{theorem}\label{thm:rect}
For every continuous t-norm $T$ on $I$ and its strong endpoint lifting,
\[
\widehat T(k(p),k(q))=k(p\meet q).
\]
\end{theorem}

\begin{proof}
The endpoints $\eps(\cdot,k(p))$ and $\eps(\cdot,k(q))$ take only the values $0$ and $1$.
Every t-norm coincides with the Boolean conjunction on $\{0,1\}$, hence
\[
T(\eps(a,k(p)),\eps(a,k(q)))=1
\]
if and only if $a\le p$ and $a\le q$, that is, $a\le p\meet q$.
\end{proof}

Since $T(r,1)=r$ and $T(r,0)=0$,
\[
\eps\bigl(a,\widehat T(\ud r,k(q))\bigr)
=
\begin{cases}
r,&a\le q,\\
0,&a>q.
\end{cases}
\]
Defining the rectangular Hutton number
\[
R_{r,q}(t)=
\begin{cases}
1,&t\le0,\\
q,&0<t\le r,\\
0,&t>r,
\end{cases}
\]
we obtain
\[
\widehat T(\ud r,k(q))=R_{r,q}
\]
for every continuous t-norm $T$ on $I$ and its strong endpoint lifting: here
$r$ controls the horizontal support and $q$ controls the vertical height.

The natural negation satisfies simultaneously
\[
N(\ud r)=\ud{1-r}
\qquad\text{and}\qquad
N(k(q))=k(1-q),
\]
so both axes carry the standard complement.

\subsection{Failure of prelinearity}

\begin{proposition}\label{prop:nonprelinear}
For every continuous t-norm $T$ on $I$, the resulting residuated Hutton
lattice fails prelinearity: there exist $x,z\in[0,1](I)$ such that
\[
(x\Rightarrow_T z)\join(z\Rightarrow_T x)\ne\ud1.
\]
Hence none of these algebras is a BL-algebra.
\end{proposition}
\begin{proof}
Choose $0<r,q<1$, put $x=\ud r$, $z=k(q)$, and write
$n_T(r)=r\to_T0$. Since $T(r,1)=r>0$ and the residual maximum is
attained, $n_T(r)<1$. The residual formula gives
\[
\eps\bigl(a,x\Rightarrow_T z\bigr)=
\begin{cases}1,&a\le q,\\n_T(r),&a>q,\end{cases}
\qquad \eps\bigl(a,z\Rightarrow_T x\bigr)=r.
\]
Their finite lattice join has endpoint $1$ for $a\le q$. For $a>q$
its endpoint is $m=\max\{r,n_T(r)\}<1$, so the join is not $\ud1$.
\end{proof}

The pair above verifies the obstruction inside the Hutton carrier;
ambient counterexamples are given in \cite{Zhang2016}. Divisibility can
also fail. For the product example following
Theorem~\ref{thm:residuation}, the residual is $\ud{1/2}$, so
$\eps\bigl(\cdot,\widehat T_P(x,x\Rightarrow_{T_P}z)\bigr)$ equals $2/5$ on $(0,1/2]$
and $1/10$ above $1/2$. In contrast, $\eps(\cdot,x\meet z)$ equals $2/5$ and
$1/5$ on those intervals. Thus
$\widehat T_P(x,x\Rightarrow_{T_P}z)\ne x\meet z$.

\subsection{Idempotents and powers}\label{sec:idem}
For related convolution idempotency results, see \cite{ZhangHu2022}.
Here the characterization follows directly from the endpoint formula.

\begin{proposition}\label{prop:idem}
For a continuous t-norm $T$, an element $x\in[0,1](I)$ is idempotent with
respect to $\widehat T$ if and only if
\[
\{\eps(a,x):a\in(0,1]\}\subseteq\operatorname{Idem}(T),
\]
where
\[
\operatorname{Idem}(T)
=\{r\in I:T(r,r)=r\}.
\]
\end{proposition}

\begin{proof}
By the uniqueness of the endpoint representation, $\widehat T(x,x)=x$ is
equivalent to $T(\eps(a,x),\eps(a,x))=\eps(a,x)$ for all $a$.
\end{proof}

\begin{corollary}\label{cor:idem}
The idempotent elements of the lifted product t-norm and the lifted
\L ukasiewicz t-norm are exactly the rectangular elements:
\[
\operatorname{Idem}(\widehat T_P)
=
\operatorname{Idem}(\widehat T_L)
=\{k(q):q\in I\}.
\]
\end{corollary}

\begin{proof}
The idempotents of $T_P$ and $T_L$ on $I$ are only $0$ and $1$
\cite{Klement2000}. By Proposition~\ref{prop:idem}, an idempotent $x$ must
satisfy $\eps(a,x)\in\{0,1\}$ for all $a$; combined with monotonicity
and the left-continuity \eqref{eq:E-left}, this forces
\[
\eps(a,x)=
\begin{cases}
1,&a\le q,\\
0,&a>q
\end{cases}
\]
for some $q\in I$, that is, $x=k(q)$.
\end{proof}

The product t-norm on $I$ has only the idempotents $0$ and $1$, whereas
its Hutton lifting has a continuum of non-sharp idempotents. Strictness
and the Archimedean property on $I$ therefore do not extend to the whole
Hutton interval.

There is no conflict with the Archimedean result for $T_1\star T_2$ in
\cite[Proposition~3.9]{WuSunLai2026}, which assumes that both component
t-norms are Archimedean. The lifted product considered here corresponds
to $T_P\star T_M$, and $T_M$ is not Archimedean. The relevant conclusion
here is convergence in $\tau_{\mathrm{ep}}$, rather than merely the
infimum of a power sequence in the lattice order.

The behaviour of product powers also reveals a boundary phenomenon.
For $x\in[0,1](I)$, write
\[
x^{\otimes n}
=\underbrace{x\otimes\cdots\otimes x}_{n\text{ times}},
\]
and put, with $\bigvee\emptyset=0$,
\[
q_x=\bigvee\{a\in(0,1]:\eps(a,x)=1\}.
\]

For the product lifting, convergence of powers depends on a boundary
endpoint.

\begin{proposition}\label{prop:power-convergence}
If $q_x=1$, then $x=\ud1$ and the sequence $(x^{\otimes n})$ is
constant. If $q_x<1$, then
\[
x^{\otimes n}\longrightarrow k(q_x)
\quad\text{in }\tau_{\mathrm{ep}}
\quad\Longleftrightarrow\quad
\sigma(1-q_x,x)<1.
\]
If the boundary condition fails, the sequence has no limit in
$\tau_{\mathrm{ep}}$.
\end{proposition}

\begin{proof}
The endpoint formulas for the product give
\[
\eps(a,x^{\otimes n})=\eps(a,x)^n,
\qquad
\sigma(a,x^{\otimes n})=\sigma(a,x)^n.
\]
Since the set $\{a:\eps(a,x)=1\}$ is an initial interval and the first
endpoint is left-continuous, its supremum $q_x$ belongs to that set when
$q_x>0$. Hence
\[
\lim_{n\to\infty}\eps(a,x)^n
=
\begin{cases}
1,&\eps(a,x)=1,\\
0,&\eps(a,x)<1.
\end{cases}
\]
Thus the $\varepsilon$-coordinates converge to those of $k(q_x)$.
Suppose $q_x<1$. If $a<1-q_x$, then $1-a>q_x$, and monotonicity gives
$\sigma(a,x)<1$. If $a>1-q_x$, then $1-a<q_x$, so
$\sigma(a,x)=1$. Therefore, away from $a=1-q_x$, the limit of
$\sigma(a,x)^n$ agrees with the corresponding $\sigma$-coordinate of
$k(q_x)$. At the boundary it agrees if and only if
$\sigma(1-q_x,x)<1$.

If the boundary condition fails, the $\varepsilon$-coordinates determine
$k(q_x)$ as the only possible limit, whereas the boundary
$\sigma$-coordinate remains equal to $1$ instead of converging to $0$.
Thus no limit exists in $\tau_{\mathrm{ep}}$. Finally, if $q_x=1$, then
left-continuity forces $\eps(a,x)=1$ for every $a\in(0,1]$, so
$x=\ud1$.
\end{proof}

For example, the triangular element with
$\eps(a,x)=1-a$ and $\sigma(a,x)=a$ has $q_x=0$ but
$\sigma(1,x)=1$, and its powers do not converge in $\tau_{\mathrm{ep}}$.

The lifted product is not Archimedean as a t-norm on the complete
lattice $[0,1](I)$: its nontrivial rectangular idempotents prevent their
powers from decreasing to $\ud0$. Its restriction to the sharp axis is
nevertheless strict.

\section{Conclusion}\label{sec:conclusion}

Exact endpoint prescriptions are constrained across grades. Weak
liftability is characterized by preservation of decreasing limits, while
endpoint locality and the sharp axis characterize the strong liftings of
continuous t-norms. In the weakly liftable class, residuation is equivalent
to continuity and requires a cross-grade envelope. The endpoint and
$D$-induced topologies impose different continuity conditions.

The canonical axes further exhibit failure of prelinearity, additional
idempotents, and boundary-sensitive product powers. These conclusions are
specific to endpoint-local operations, and the $D$-continuity criterion is
proved only for the product lifting.

Although $T\star T_M$ is a t-norm for every scalar $T$
\cite[Theorem~4.2]{WuSunLai2026}, exact first-endpoint realizability in the
left-continuous model additionally requires the decreasing-limit condition
of Theorem~\ref{thm:weakcriterion}. Two questions remain.

\begin{problem}\label{prob:Dgeneral}
For a continuous t-norm $T$ on $I$, characterize the elements
$z\in[0,1](I)$ for which $x\mapsto\widehat T(x,z)$ is continuous for
$\FTop_D$. Theorem~\ref{thm:transl} settles the product case, but its
sharpness criterion need not extend to other liftings.
\end{problem}

\begin{problem}
Classify the Hutton t-norms that are not endpoint-local. In particular,
determine which pair-induced operations $T_1\star T_2$, after passage
between the right- and left-continuous models, are endpoint-local, admit
lattice residua, or are continuous for $\tau_{\mathrm{ep}}$ or
$\FTop_D$.
\end{problem}

\section*{Funding}
This work was supported by the National Natural Science Foundation of
China (Grant Nos. 12671553; 12671558; 12271036).

\section*{Declaration of competing interest}
The authors declare that they have no known competing financial
interests or personal relationships that could have appeared to
influence the work reported in this paper.

\section*{Data availability}
No external dataset was used in this theoretical study.


\end{document}